\documentclass[a4paper,12pt,oneside]{article}

\usepackage{amsmath,amssymb,amsthm}
\usepackage{mathtools} 
\allowdisplaybreaks[4]

\usepackage{fullpage}
\usepackage[english]{babel}

\usepackage{cite}
\usepackage{xcolor}
\usepackage{thmtools}
\usepackage[hypertexnames=false,setpagesize=false]{hyperref}
\usepackage[capitalize,nameinlink,noabbrev,nosort]{cleveref}
\hypersetup{
    colorlinks=true,
    linkcolor=brown,
    citecolor=brown,
    filecolor=brown,
    urlcolor=brown
}
\usepackage{autonum} 
\crefname{equation}{}{}
\numberwithin{equation}{section}

\newcommand{\HGF}[5]
    {\,_{#1}F_{#2}\left(\left.
        \begin{matrix}
            {#3}\\
            {#4}
        \end{matrix}\,\right|{#5}\right)
    }
\newcommand{\qHGF}[5]
    {\,_{#1}\phi_{#2}\left(\left.
        \begin{matrix}
            {#3}\\
            {#4}
        \end{matrix}\,\right|{#5}\right)
    }
\newcommand{\CC}{\mathbb{C}}
\newcommand{\ZZ}{\mathbb{Z}}
\providecommand{\keywords}[1]
    {\small\textbf{\textit{Keywords---}} #1}

\theoremstyle{plain}
\newtheorem{thm}{Theorem}[section]
\crefname{thm}{Theorem}{Theorems}
\newtheorem{lem}[thm]{Lemma}
\crefname{lem}{Lemma}{Lemmas}
\newtheorem{prop}[thm]{Proposition}
\crefname{prop}{Proposition}{Propositions}
\newtheorem{coro}{Corollary}[thm]
\crefname{coro}{Corollary}{Corollaries}

\theoremstyle{definition}
\newtheorem{ex}[thm]{Example}
\crefname{ex}{Example}{Examples}
\title{Hypergeometric evaluations via Euler's telescoping}
\author{Yuta Kadono}
\date{}

\begin{document}
\maketitle

	\begin{abstract}
		In this paper, we establish a pair of summation formulas for basic hypergeometric series by means of Euler's 
		telescoping identity. 
		Our approach is based on polynomial factorizations and yields evaluations in terms of quotients of infinite 
		$q$-shifted factorials without imposing degree restrictions on the underlying polynomials. 
		By taking suitable classical limits, we also obtain evaluations of generalized hypergeometric series at unity 
		in terms of gamma functions. 
		We show the applicability of our results through various explicit examples, including a family arising 
		from Chebyshev polynomials of the first kind and families of evaluations at arbitrary positive integral powers 
		of the base.
	\end{abstract}

\section{Introduction}
	For $n\ge0$ put $(a)_n=\prod_{j=0}^{n-1}(a+j)$ and $(a;q)_n=\prod_{j=0}^{n-1}(1-aq^j)$, with empty products equal 
	to one. 
	We use \emph{hypergeometric series} and \emph{basic hypergeometric series} 
		\begin{align}
			\HGF{s+1}
					{s}
					{\alpha_{0},\,\alpha_{1},\,\dots,\,\alpha_{s}}
					{\beta_{1},\dots,\beta_{s}}
					{z}
			&=\sum_{n=0}^{\infty}
				\frac{(\alpha_{0},\,\alpha_{1},\,\dots,\,\alpha_{s})_{n}}{(\beta_{1},\,\dots,\,\beta_{s},\,1)_{n}}z^{n},\\
			\qHGF{s+1}
						{s}
						{a_{0},\,a_{1},\,\dots,\,a_{s}}
						{b_{1},\ldots,b_{s}}
						{q;z}
			 &=\sum_{n=0}^{\infty}\frac{(a_{0},\,a_{1},\,\dots,\,a_{s};q)_{n}}{(b_{1},\,\dots,\,b_{s},\,q;q)_{n}}z^{n}.
		\end{align}
	Ordinary denominator parameters are excluded from $\ZZ_{\le0}$, and basic denominator parameters from 
	$\{q^{-j}:j\ge0\}$. 
	Throughout the sections on basic hypergeometric series, we assume $0<|q|<1$. 

	One of the classical applications of telescoping in the theory of $q$-series can be found in Euler's proof of the 
	pentagonal number theorem (see c.f., \cite{Euler1775}). 
	Euler established an elementary identity which, in modern notation, can be written in the finite form
		\begin{align}
			\prod_{j=1}^{N}(1-x_{j})
			=1-\sum_{n=1}^{N}x_{n}\prod_{j=1}^{n-1}(1-x_{j}).
		\end{align}

	The applicability of this identity to hypergeometric summation has been extensively demonstrated by 
	Bhatnagar \cite{Bhatnagar2011}, who reformulated it as Euler's telescoping lemma and used it to 
	derive various terminating hypergeometric and basic hypergeometric summation formulas. 
	In the classical setting, summation formulas under algebraic constraints on the parameters were obtained by Slater 
	\cite{Slater1966} (see \cref{ex:slater}).

	In this paper, we investigate a class of nonterminating basic hypergeometric series whose parameters arise from the 
	factorizations of polynomials satisfying a relation of the form
		\begin{align}
			h_{q}(T)-f_{q}(T)=CT^{k}g_{q}(T).
		\end{align}
	The linear factors of these polynomials determine the parameters of the resulting series, while the order of 
	vanishing of the difference $h_{q}-f_{q}$ at the origin $T=0$ determines its argument. 

	Our main result is the following.
		\begin{thm}\label{thm:qmain}
			Let $f_{q}$ and $g_{q}$ have constant term one, with actual degrees $d$ and $e$. 
			Write 
				\begin{align}
					f_{q}(T)&=\prod_{i=1}^{d}(1-a_{i}T),\qquad
					g_{q}(T)=\prod_{j=1}^{e}(1-b_{j}T),\nonumber\\
					h_{q}(T)&=f_{q}(T)+CT^{k}g_{q}(T)=\prod_{\ell=1}^{r}(1-c_{\ell} T),
					\qquad r=\deg h_q,\label{eq:qsetup}
				\end{align}
			where $a_{i}$, $b_{j}$, and $c_{\ell}$ are all nonzero, and $k$ is a positive integer. 
			In \cref{eq:qsetup}, assume $C\ne0$ and the lattice conditions
				\begin{align}
					f_q(q^n)g_q(q^n)h_q(q^n)\ne0\qquad(n\ge1).\label{eq:latcond}
				\end{align}
			No degree bound is imposed. Set $K=\max\{d,r\}$ and define the lists
				\begin{align}
					\mathcal{A}&=(qa_{1},\,\dots,\,qa_{d},\,\underbrace{0,\,\dots,\,0}_{K-d}),&
					\mathcal{A'}&=(q^{2}a_{1},\,\ldots,q^{2}a_{d},\,\underbrace{0,\,\dots,\,0}_{K-d}),\\
					\mathcal{B}&=(qb_{1},\,\dots,\,qb_{e}),&
					\mathcal{B'}&=(q^{2}b_{1},\,\dots,\,q^{2}b_{e})\\
					\mathcal{C}&=(qc_{1},\,\dots,\,qc_{r},\,\underbrace{0,\,\dots,\,0}_{K-r}),&
					\mathcal{C'}&=(q^{2}c_{1},\,\ldots,\,q^{2}c_{r},\,\underbrace{0,\,\dots,\,0}_{K-r}).
				\end{align}
			Commas joining lists in a parameter array denote concatenation. 
			Then 
				\begin{align}
					\qHGF{K+e+1}
								{K+e}
								{q,\mathcal{A},\mathcal{B'}}
								{\mathcal{C'},\mathcal{B}}
								{q;q^{k}}
					&=\frac{h_q(q)}{Cq^{k}g_q(q)}\left(1-\frac{(qa_{1},\,\dots,\,qa_{d};q)_\infty}
					{(qc_{1},\,\dots,\,qc_{r};q)_\infty}\right),\label{eq:qgeneral}\\
					\qHGF{K+e+1}
								{K+e}
								{q,\mathcal{C},\mathcal{B'}}
								{\mathcal{A'},\mathcal{B}}
								{q;q^{k}}
					&=\frac{f_q(q)}{Cq^{k}g_q(q)}\left(
						\frac{(qc_{1},\,\dots,\,qc_{r};q)_\infty}{(qa_{1},\,\dots,\,qa_{d};q)_\infty}-1
						\right).\label{eq:qgeneralinv}
				\end{align}
		\end{thm}
	In particular, when $e\le d-k$ (equivalently $K=d$), the formulas simplify as follows. 
		\begin{coro}\label{thm:qbounded}
			Under the assumptions of \cref{thm:qmain}, suppose further that $e\le d-1$ and $k=1$.
			If $r<d$, extend the list $(c_1,\dots,c_r)$ by setting $c_{r+1}=\dots=c_d=0$. 
			Then 
				\begin{align+}
				\qHGF{d+e+1}
								{d+e}
								{q,qa_{1},\,\dots,\,qa_{d},q^{2}b_{1},\,\dots,\,q^{2}b_{e}}
								{q^{2}c_{1},\dots,q^{2}c_{d},qb_{1},\ldots,qb_{e}}
								{q;q}
				&=\frac{h_{q}(q)}{Cqg_{q}(q)}\left(
					1-\frac{(qa_{1},\,\dots,\,qa_{d};q)_{\infty}}{(qc_{1},\,\dots,\,qc_{r};q)_\infty}
					\right),\\
				\qHGF{d+e+1}
							{d+e}
							{q,qc_{1},\,\dots,\,qc_{d},q^{2}b_{1},\,\dots,\,q^{2}b_{e}}
							{q^{2}a_{1},\,\dots,\,q^{2}a_{d},qb_{1},\,\dots,\,qb_{e}}
							{q;q}
				&=\frac{f_{q}(q)}{Cqg_{q}(q)}\left(
					\frac{(qc_{1},\,\dots,\,qc_{r};q)_{\infty}}{(qa_{1},\,\dots,\,qa_{d};q)_{\infty}}-1
					\right).
				\end{align+}
		\end{coro}

	Moreover, taking a suitable classical limit, we obtain classical evaluations. 
		\begin{coro}\label{coro:classicmain}
			Let $f$ and $g$ be monic polynomials over $\CC$ of degrees $d$ and $e$, respectively, with $e\le d-2$. 
			Write 
				\begin{align}
					f(T)&=\prod_{i=1}^{d}(T-\alpha_{i}),\qquad
					g(T)=\prod_{j=1}^{e}(T-\beta_{j}),\nonumber\\
					h(T)&=f(T)+Cg(T)=\prod_{i=1}^{d}(T-\gamma_{i}).\label{eq:setup}
				\end{align}
			Suppose $C\ne 0$ and $f(n)g(n)h(n)\ne0$ for every positive integer $n$. 
			Then 
				\begin{align+}
					\HGF{d+e+1}
								{d+e}
								{1,1-\alpha_{1},\,\dots,1-\alpha_{d},\,2-\beta_{1},\,\dots,\,2-\beta_{e}}
								{2-\gamma_{1},\,\dots,\,2-\gamma_{d},\,1-\beta_{1},\,\dots,\,1-\beta_{e}}
								{1}
					&=\frac{h(1)}{Cg(1)}\left(
						1-\prod_{i=1}^{d}\frac{\Gamma(1-\gamma_{i})}{\Gamma(1-\alpha_{i})}
						\right),\\
					\HGF{d+e+1}
								{d+e}
								{1,1-\gamma_{1},\,\dots,1-\gamma_{d},\,2-\beta_{1},\,\dots,\,2-\beta_{e}}
								{2-\alpha_{1},\,\dots,\,2-\alpha_{d},\,1-\beta_{1},\,\dots,\,1-\beta_{e}}
								{1}
					&=\frac{f(1)}{Cg(1)}\left(
						\prod_{i=1}^{d}\frac{\Gamma(1-\alpha_{i})}{\Gamma(1-\gamma_{i})}-1
						\right).\label{eq:classhypinv}
				\end{align+}
		\end{coro}

	The proof is based on the infinite product
		\begin{align}
			P(q)
			&=\prod_{n=1}^{\infty}\frac{f_{q}(q^{n})}{h_{q}(q^{n})}
			=\prod_{n=1}^{\infty}\left(1-\frac{Cq^{kn}g_{q}(q^{n})}{h_{q}(q^{n})}\right).
		\end{align}
	The factorizations in \cref{eq:qsetup} express this product as a quotient of infinite $q$-shifted factorials. 
	Applying Euler's telescoping \cref{lem:tel} to $P(q)$ yields the two basic hypergeometric evaluations. 
	Finally, the classical evaluations in \cref{coro:classicmain} follow by taking $q\to1^-$ under the specialization
		\begin{align}
			a_{i}=q^{-\alpha_{i}},\qquad
			b_{j}=q^{-\beta_{j}},\qquad
			C_{q}=C(1-q)^{d-e},
		\end{align}
	with $C_{q}$ replacing the coefficient $C$ in \cref{thm:qmain} and $h_{q}$ defined accordingly. 
	The required interchanges of limits with infinite sums and products are justified by uniform summable bounds.

	As a concrete example of \cref{thm:qmain}, we consider an interesting family of basic hypergeometric evaluations 
	arising from the factorizations of Chebyshev polynomials of the first kind (see \cref{ex:chebyshev}). 
	The remainder of this paper is organized as follows.

	\cref{sec:proofs} is devoted to the proofs of the main results. 
	In \cref{sec:examples}, we present various specializations and explicit evaluations, together with 
	their classical limits where applicable. 
	We also discuss examples that fall outside the scope of \cref{thm:qbounded}. 

\section{Proofs of the summation formulas}\label{sec:proofs}
\subsection{Proof of \cref{thm:qmain} and \cref{thm:qbounded}}
	We first recall Euler's telescoping identity, which will be used in the proof of \cref{thm:qmain}, 
	and include a short proof. 
	\begin{lem}[Euler's telescoping]\label{lem:tel}
		Let $x_{n}\in{\CC}$, $\sum_{n\ge1}|x_n|<\infty$, and $1-x_n\ne0$ for every $n$. 
		Then for every $N\ge 1$, one has 
			\begin{align}
				P_{N}\coloneqq\prod_{n=1}^{N}(1-x_{n})
				=1-\sum_{n=1}^{N}x_{n}\prod_{k=1}^{n-1}(1-x_{k}),\label{eq:tel}\\
			\end{align}
		In particular, as formal power series in the variables xn, or under any specialization for which both sides 
		converge absolutely, one has 
			\begin{align}
				\prod_{n=1}^{\infty}(1-x_{n})
				=1-\sum_{n=1}^{\infty}x_{n}\prod_{k=1}^{n-1}(1-x_{k}).
			\end{align}
	\end{lem}
	\begin{proof}
		Set $P_{0}=1$. 
		Subtracting consecutive partial products gives $P_{\ell}-P_{\ell-1}=-x_{\ell}P_{\ell-1}$. 
		Summing over $1\le \ell\le N$ proves the finite identities. 
		To justify passage to the limit, set
			\begin{align}
				S\coloneqq\sum_{n=1}^{\infty}|x_n|<\infty.
			\end{align}
		Since
			\begin{align}
				|P_N|
				\le\prod_{n=1}^{N}(1+|x_n|)
				\le e^{S},
			\end{align}
		we have
			\begin{align}
				\sum_{n=1}^{\infty}|x_nP_{n-1}|
				\le e^S S<\infty.
			\end{align}
		The finite identity therefore shows that $P_{N}$ has a limit, 
		and letting $N\to\infty$ yields the infinite identity.
	\end{proof}

	We now apply \cref{lem:tel} to prove \cref{thm:qmain}.
	\begin{proof}[Proof of \cref{thm:qmain}]
		Set 
			\begin{align}
				x_{n}
				=\frac{Cq^{kn}g_{q}(q^{n})}{h_{q}(q^{n})}
				=1-\frac{f_{q}(q^{n})}{h_{q}(q^{n})}.
			\end{align}
		Since $f_{q}$, $g_{q}$, and $h_{q}$ have constant term one, $x_{n}=O(|q|^{n})$ as $n\to\infty$. 
		The nonvanishing assumptions allow both identities in \cref{lem:tel}. 
		They give
			\begin{align}
				P(q)
				=1-C\sum_{n\ge0}\frac{q^{k(n+1)}g_{q}(q^{n+1})}{h_{q}(q^{n+1})}
					\prod_{m=0}^{n-1}\frac{f_{q}(q^{m+1})}{h_{q}(q^{m+1})}.\label{eq:qsafe}
			\end{align}
		Using
			\begin{align}
				\prod_{m=0}^{n-1}f_{q}(q^{m+1})
				&=\prod_{m=0}^{n-1}\prod_{i=1}^{d}(1-a_{i}q^{m+1})
				=\prod_{i=1}^{d}(qa_{i};q)_{n},\\
				\prod_{m=0}^{n}h_{q}(q^{m+1})
				&=\prod_{m=0}^{n}\prod_{\ell=1}^{r}(1-c_{\ell}q^{m+1})
				=\prod_{\ell=1}^{r}(1-c_{\ell}q)(q^{2}c_{\ell};q)_{n}
				=h_{q}(q)\prod_{\ell=1}^{r}(q^{2}c_{\ell};q)_{n},\\
				g_{q}(q^{n+1})
				&=\prod_{j=1}^{e}(1-b_{j}q^{n+1})
				=\prod_{j=1}^{e}(1-b_{j}q)\frac{(q^{2}b_{j};q)_{n}}{(qb_{j};q)_{n}}
				=g_{q}(q)\prod_{j=1}^{e}\frac{(q^{2}b_{j};q)_{n}}{(qb_{j};q)_{n}}.
			\end{align}
		in the resulting summands yields
			\begin{align}
				P(q)&=1-\frac{Cq^{k}g_q(q)}{h_q(q)}\sum_{n\ge0}q^{kn}
				\frac{\prod_i(qa_i;q)_n\prod_j(q^2b_j;q)_n}{\prod_\ell(q^2c_\ell;q)_n\prod_j(qb_j;q)_n}.
			\end{align}

		On the other hand, by using factoring the finite products shows directly
			\begin{align}
				P(q)=\frac{(qa_{1},\,\dots,\,qa_{d};q)_{\infty}}{(qc_{1},\,\dots,\,qc_{r};q)_{\infty}}. 
			\end{align}
		The numerator and denominator products converge to nonzero values, since their factors are nonzero and differ 
		from one by absolutely summable sequences. 
		Inserting $(q;q)_{n}/(q;q)_{n}=1$ and adjoining the zero parameters specified in the theorem identifies the 
		sum with the basic hypergeometric series in \cref{eq:qgeneral}.
		Rearranging proves that identity. 

		To prove \cref{eq:qgeneralinv}, apply \cref{lem:tel} with $x_n$ replaced by
			\begin{align}
				y_n
				&=-\frac{x_n}{1-x_n}
				=-\frac{Cq^{kn}g_q(q^n)}{f_q(q^n)}
				=1-\frac{h_q(q^n)}{f_q(q^n)}.
			\end{align}
		Again, $y_{n}=O(|q|^{n})$ and $1-y_{n}\ne 0$, so the hypotheses of the lemma are satisfied. 
		We obtain
			\begin{align}
			P(q)^{-1}
			&=1+\frac{Cq^{k}g_q(q)}{f_q(q)}
			\sum_{n=0}^{\infty}q^{kn}\frac{\prod_{\ell}(qc_{\ell};q)_{n}\prod_{j}(q^{2}b_{j};q)_{n}}
				{\prod_{i}(q^{2}a_{i};q)_{n}\prod_{j}(qb_{j};q)_{n}}.
			\end{align}
		Using the reciprocal of the infinite-product expression for $P(q)$, inserting $(q;q)_n/(q;q)_n=1$, 
		and adjoining the prescribed zero parameters now yields \cref{eq:qgeneralinv}. 
	\end{proof}

	\cref{thm:qbounded} follows from \cref{thm:qmain} immediately under the degree bound $r\le d$ and $k=1$. 

\subsection{Proof of \cref{coro:classicmain}}\label{sec:limit}
	For $0<q<1$, define
		\begin{align}
			f_q(T)&=\prod_{i=1}^{d}(1-q^{-\alpha_i}T),\quad
			g_q(T)=\prod_{j=1}^{e}(1-q^{-\beta_j}T),\nonumber\\
			C_q&=C(1-q)^{d-e},\quad
			h_q(T)=f_q(T)+C_qTg_q(T).
		\end{align}
	For each fixed positive integer $k$,
		\begin{align}
			\frac{f_q(q^k)}{(1-q)^d}\longrightarrow f(k),\quad
			\frac{g_q(q^k)}{(1-q)^e}\longrightarrow g(k),\quad
			\frac{h_q(q^k)}{(1-q)^d}\longrightarrow h(k).
			\label{eq:pcl-fixed-limits}
		\end{align}
	Thus, for any fixed $N$, all required factors at $q,\ldots,q^N$ are nonzero when $q$ is sufficiently close to $1$. 
	Let $u_{n},v_{n}$ denote the $n$th summands, indexed from $n=0$, of the two classical series in 
	\cref{coro:classicmain}, and set 
		\begin{align}
			P_{N}\coloneqq\prod_{k=1}^{N}\frac{f(k)}{h(k)},\qquad 
			P_0=1.
		\end{align}
	Taking $q\to 1^{-}$ in the finite telescoping identities used in the proof of \cref{thm:qmain}, and identifying 
	the summands by factorization, gives
		\begin{align}
			\sum_{n=0}^{N-1}u_{n}
			&=\frac{h(1)}{Cg(1)}(1-P_{N}),\\
			\sum_{n=0}^{N-1}v_{n}
			&=\frac{f(1)}{Cg(1)}(P_N^{-1}-1).
		\end{align}
	Since $\deg(h-f)\le d-2$, we have $\sum_{i=1}^{d}\alpha_{i}=\sum_{i=1}^{d}\gamma_{i}$. 
	Hence the gamma-ratio asymptotic (see cf., \cite{NIST:DLMF}) yields
		\begin{align}
			P_{N}
			&=\prod_{i=1}^{d}\frac{(1-\alpha_{i})_{N}}{(1-\gamma_{i})_{N}}
			=\prod_{i=1}^{d}\frac{\Gamma(1-\gamma_{i})}{\Gamma(1-\alpha_{i})}
				\frac{\Gamma(N+1-\alpha_{i})}{\Gamma(N+1-\gamma_{i})}
			\longrightarrow
			\prod_{i=1}^{d}\frac{\Gamma(1-\gamma_{i})}{\Gamma(1-\alpha_{i})}.
		\end{align}
	The limit is finite and nonzero by the lattice assumptions. 
	Letting $N\to\infty$ in the two finite identities proves both evaluations. 

\section{Specializations and explicit evaluations}\label{sec:examples}
\subsection{Examples of \cref{thm:qbounded} and \cref{coro:classicmain}}
	Each example is presented first as a basic hypergeometric evaluation and then as its classical limit. 
		\begin{ex}
			Let $a,c\in\mathbb{C}$ satisfy $qa\ne c$, $aq^{n}\ne1$ for every nonnegative integer $n$, 
			and $cq^m\ne 1$ for every integer $m\ge -1$. 
			Set
				\begin{align}
					f_q(T)=1-\frac{a}{q}T,\quad
					h_q(T)=1-\frac{c}{q^2}T,\quad
					g_q(T)=1,\quad
					C=\frac{qa-c}{q^2}.
				\end{align}
			Then $h_q(T)=f_q(T)+CTg_q(T)$ and $C\ne0$. 
			Under the lattice nonvanishing conditions, \cref{thm:qbounded} gives
				\begin{align+}
					\qHGF{2}
								{1}
								{q,a}
								{c}
								{q;q}
					=\frac{q-c}{qa-c}\left(1-\frac{(a;\,q)_{\infty}}{(c/q;\,q)_{\infty}}\right)
					=q\frac{(c/q;q)_{\infty}-(a;q)_{\infty}}{(qa-c)(c;q)_{\infty}}.\label{eq:linear-q}
				\end{align+}
			Moreover, for real numbers $\alpha>0$ and $\beta>\alpha+1$, we have
				\begin{align+}
					\lim_{q\to1^-}\qHGF{2}{1}{q,q^{\alpha}}{q^{\beta}}{q;q}
					&=\HGF{2}
								{1}
								{1,\alpha}
								{\beta}
								{1}
					=\frac{\beta-1}{\beta-\alpha-1}.\label{eq:linear-classical}
				\end{align+}
		\end{ex}

		\begin{ex}[Slater's summation formula]\label{ex:slater}
			Let $s$ be a positive integer, and let $\alpha_{1},\dots,\alpha_{s+1}$ and $\beta_{1},\dots,\beta_{s}$ 
			be complex numbers satisfying
				\begin{align}
					\prod_{i=1}^{s+1}(T+\alpha_{i})-T\prod_{j=1}^{s}(T+\beta_{j})=\prod_{i=1}^{s+1}\alpha_{i}.
				\end{align}
			Assume that $\alpha_{i}\notin\ZZ_{\leq0}$ and $\beta_{j}\notin\ZZ_{\leq-1}$.

			For $0<q<1$, put
				\begin{align}
					a_{i}(q)&=1-(1-q)\alpha_{i},\qquad 1\leq i\leq s+1,\\
					b_{j}(q)&=1-(1-q)\beta_{j},\qquad 1\leq j\leq s,
				\end{align}
			and set
				\begin{align}
					f_{q}(T)&=\prod_{i=1}^{s+1}(1-a_{i}(q)T),\\
					h_{q}(T)&=(1-T)\prod_{j=1}^{s}(1-b_{j}(q)T).
				\end{align}
			Replacing $T$ by $(1-T)/((1-q)T)$ in the above polynomial identity, we obtain
				\begin{align}
					h_{q}(T)-f_{q}(T)=-(1-q)^{s+1}\prod_{i=1}^{s+1}\alpha_{i}\,T^{s+1}.
				\end{align}
			Hence we take
				\begin{align}
					C_{q}=-(1-q)^{s+1}\prod_{i=1}^{s+1}\alpha_{i},\qquad g_{q}(T)=1.
				\end{align}
			For $q$ sufficiently close to one, we have $d=r=k=s+1$ and $e=0$.

			Under the lattice nonvanishing conditions, \cref{thm:qmain} gives
			\begin{align+}
				&\qHGF{s+2}
							{s+1}
							{q,\,qa_{1}(q),\,\dots,\,qa_{s+1}(q)}
							{q^{2},\,q^{2}b_{1}(q),\,\dots,\,q^{2}b_{s}(q)}
							{q;q^{s+1}}
				=\frac{h_{q}(q)}{C_{q}q^{s+1}}\left(
					1-\frac{(qa_{1}(q),\,\dots,\,qa_{s+1}(q);q)_{\infty}}{(q,\,qb_{1}(q),\,\dots,\,qb_{s}(q);q)_{\infty}}
				\right).
			\end{align+}

			Since $h_{q}(1)=0$ and $f_{q}(1)=-C_{q}$, separating the initial term and shifting the summation index yields 
				\begin{align+}
					&\qHGF{s+1}
								{s}
								{a_{1}(q),\,\dots,\,a_{s+1}(q)}
								{qb_{1}(q),\,\dots,\,qb_{s}(q)}
								{q;q^{s+1}}\notag\\
					&\qquad=1-\frac{C_{q}q^{s+1}}{h_{q}(q)}
					\qHGF{s+2}
								{s+1}
								{q,\,qa_{1}(q),\,\dots,\,qa_{s+1}(q)}
								{q^{2},\,q^{2}b_{1}(q),\,\dots,\,q^{2}b_{s}(q)}
								{q;q^{s+1}}.
				\end{align+}
			Substituting the preceding evaluation, we obtain
				\begin{align+}
					&\qHGF{s+1}
								{s}
								{a_{1}(q),\,\dots,\,a_{s+1}(q)}
								{qb_{1}(q),\,\dots,\,qb_{s}(q)}
								{q;q^{s+1}}
					=\frac{(qa_{1}(q),\,\dots,\,qa_{s+1}(q);q)_{\infty}}{(q,\,qb_{1}(q),\,\dots,\,qb_{s}(q);q)_{\infty}}.
					\label{eq:qslater}
				\end{align+}

			For the classical configuration, note that
				\begin{align}
					\frac{\log a_{i}(q)}{\log q}&\longrightarrow\alpha_{i},\qquad
					\frac{\log b_{j}(q)}{\log q}\longrightarrow\beta_{j}\qquad(\text{as }q\to1^{-}).
				\end{align}

			To justify the classical limit, put
				\begin{align}
					x_{n,q}\coloneqq\frac{q^{-n}-1}{1-q}.
				\end{align}
			Then $x_{n,q}\geq n$ and $x_{n,q}\to n$ as $q\to1^{-}$ for every positive integer $n$. 
			Moreover,
				\begin{align}
					\frac{f_{q}(q^{n})}{h_{q}(q^{n})}
					&=\frac{\prod_{i=1}^{s+1}(x_{n,q}+\alpha_{i})}{x_{n,q}\prod_{j=1}^{s}(x_{n,q}+\beta_{j})}
					=1+\frac{\prod_{i=1}^{s+1}\alpha_{i}}{x_{n,q}\prod_{j=1}^{s}(x_{n,q}+\beta_{j})}.
				\end{align}
			Consequently, the lattice nonvanishing conditions hold for $q$ sufficiently close to one, and
				\begin{align}
					\frac{f_{q}(q^{n})}{h_{q}(q^{n})}-1=O(n^{-s-1})
				\end{align}
			uniformly for such $q$. 

			Thus the infinite product converges uniformly near $q=1$. 
			The same estimate, applied to the differences of consecutive partial products, gives a uniform summable 
			bound for the summands in \cref{eq:qslater}. 
			Letting $q\to1^{-}$, we obtain 
				\begin{align+}
					\HGF{s+1}
								{s}
								{\alpha_{1},\,\dots,\,\alpha_{s+1}}
								{\beta_{1}+1,\,\dots,\,\beta_{s}+1}
								{1}
					&=\prod_{n=1}^{\infty}\frac{\prod_{i=1}^{s+1}(n+\alpha_{i})}{n\prod_{j=1}^{s}(n+\beta_{j})}
					=\frac{\prod_{j=1}^{s}\Gamma(1+\beta_{j})}{\prod_{i=1}^{s+1}\Gamma(1+\alpha_{i})},
				\end{align+}
			which recovers Slater's summation formula \cite{Slater1966}.
		\end{ex}

		\begin{ex}
			For $d=4$, $e=2$, set
				\begin{align}
					f_{q}=(1-qT)^{4},\quad 
					h_{q}=(1-T)^{2}(1-q^{2}T)^{2},\quad
					C_{q}=-2(1-q)^{2},\quad
					g_{q}=1-\frac{(1+q)^{2}}{2}T+q^{2}T^{2}.
				\end{align}
			Put 
				\begin{align}
					g_{q}=(1-\zeta_{+}T)(1-\zeta_{-}T),
				\end{align}
			where
				\begin{align}
					\zeta_{\pm}
					\coloneqq\frac{(1+q)^{2}\pm(1-q)\sqrt{q^{2}+6q+1}}{4}
				\end{align}
			Under the lattice nonvanishing conditions, \cref{thm:qbounded} gives
				\begin{align+}
					\qHGF{5}
								{4}
								{q,\,q^{2},\,q^{2},\,q^{2}\zeta_{+},\,q^{2}\zeta_{-}}
								{q^{4},\,q^{4},\,q\zeta_{+},\,q\zeta_{-}}
								{q;q}
					&=\frac{(q+2)(q^{2}+q+1)^{2}}{2q^{2}+3q+2}.\\
					\qHGF{5}
								{4}
								{q,q,q,q^2\zeta_+,q^2\zeta_-}
								{q^3,q^3,q\zeta_+,q\zeta_-}
								{q;q}
					&=\frac{(q+2)(1+q)^2}{2q^2+3q+2}.
				\end{align+}

			For the classical configuration, write $\zeta_\pm=q^{\beta_\pm(q)}$, where
				\begin{align}
					\beta_\pm(q)
					&\coloneqq\frac{\log\zeta_\pm}{\log q}
					\longrightarrow 1\mp \frac{1}{\sqrt{2}}
					\qquad(\text{as }q\to1^-).
				\end{align}
			Letting $q\to 1^{-}$ in the two evaluations above, we obtain 
				\begin{align+}
					\HGF{5}
							{4}
							{1,\,2,\,2,\,3-1/\sqrt{2},\,3+1/\sqrt{2}}
							{4,\,4,\,2-1/\sqrt{2},\,2+1/\sqrt{2}}
							{1}
					&=\frac{27}{7},\\
					\HGF{5}
							{4}
							{1,\,1,\,1,\,3-1/\sqrt{2},\,3+1/\sqrt{2}}
							{3,\,3,\,2-1/\sqrt{2},\,2+1/\sqrt{2}}
							{1}
					&=\frac{12}{7}.
				\end{align+}
		\end{ex}

		\begin{ex} For $d=2$, $e=0$, set
				\begin{align}
					f_{q}=(1-T)(1-q^{2}T),\quad 
					h_{q}=(1-qT)^{2},\quad
					C_{q}=(1-q)^{2},\quad
					g_{q}=1.
				\end{align}
			Then \cref{thm:qbounded} gives
				\begin{align+}
					\qHGF{2}
								{1}
								{q,\,q}
								{q^{3}}
								{q;q}
					&=1+q,\quad
					\qHGF{2}
								{1}
								{q,\,q^{2}}
								{q^{4}}
								{q;q}
					=1+q+q^{2}.
				\end{align+}
			Letting $q\to1^-$, we obtain
				\begin{align+}
					\HGF{2}
								{1}
								{1,\,1}
								{3}
								{1}
					=2,\quad
					\HGF{2}
								{1}
								{1,\,2}
								{4}
								{1}
					=3.
				\end{align+}
		\end{ex}

		\begin{ex} For $d=3$, $e=1$, set
				\begin{align}
					f_{q}&=(1-q^{1/2}T)(1-q^{3/2}T)(1-q^{5/2}T),\quad 
					h_{q}=(1-q^{3/2}T)^{3},\\
					C_{q}&=q^{1/2}(1-q)^{2},\quad
					g_{q}=1-q^{3/2}T.
				\end{align}
			Then \cref{thm:qbounded} gives
				\begin{align+}
					\qHGF{2}
								{1}
								{q,\,q^{3/2}}
								{q^{7/2}}
								{q;q}
					=\frac{1-q^{5/2}}{1-q},\quad
					\qHGF{2}
								{1}
								{q,\,q^{5/2}}
								{q^{9/2}}
								{q;q}
					&=\frac{1-q^{7/2}}{1-q}.
				\end{align+}
			Letting $q\to1^-$, we obtain
				\begin{align+}
					\HGF{2}
							{1}
							{1,\,\frac{3}{2}}
							{\frac{7}{2}}
							{1}
					=\frac{5}{2},\quad
					\HGF{2}
							{1}
							{1,\,\frac{5}{2}}
							{\frac{9}{2}}
							{1}
					=\frac{7}{2}.
				\end{align+}
		\end{ex}

		\begin{ex} For $d=2$, $e=0$, set
				\begin{align}
					f_{q}(T)=(1-q^{1/2}T)(1-q^{3/2}T),\quad
					h_{q}(T)=(1-qT)^{2},\quad 
					C_{q}=q^{1/2}(1-q^{1/2})^{2},\quad
					g_{q}(T)=1.
				\end{align}
			Then \cref{thm:qbounded} gives
				\begin{align+}
					\qHGF{3}
								{2}
								{q,\,q^{3/2},\,q^{5/2}}
								{q^3,\,q^3}
								{q;q}
					&=\frac{(1+q^{1/2})^{2}(1+q)^{2}}{q^{3/2}}
					\left(1-\frac{(q^{3/2};q)_\infty(q^{5/2};q)_\infty}{(q^{2};q)_{\infty}^{2}}\right),\\
					\qHGF{3}
								{2}
								{q,\,q^{2},\,q^{2}}
								{q^{5/2},\,q^{7/2}}
								{q;q}
					&=\frac{(1-q^{3/2})(1-q^{5/2})}{q^{3/2}(1-q^{1/2})^2}
						\left(\frac{(q^2;q)_{\infty}^{2}}{(q^{3/2};q)_\infty(q^{5/2};q)_{\infty}}-1\right).
				\end{align+}
			Letting $q\to1^-$, we obtain
				\begin{align+}
					\HGF{3}
							{2}
							{1,\,3/2,\,5/2}
							{3,\,3}
							{1}
					&=16\left(1-\frac{\Gamma(2)^2}{\Gamma(3/2)\Gamma(5/2)}\right)
					=16\left(1-\frac{8}{3\pi}\right),\\
					\HGF{3}
							{2}
							{1,\,2,\,2}
							{5/2,\,7/2}
							{1}
					&=15\left(\frac{\Gamma(3/2)\Gamma(5/2)}{\Gamma(2)^2}-1\right)
					=15\left(\frac{3\pi}{8}-1\right).
				\end{align+}
		\end{ex}

		\begin{ex}
			Fix an integer $m\ge 2$. 
			Set 
				\begin{align}
					f_{q}(T)=\prod_{j=0}^{m-1}(1-q^jT),\quad
					h_{q}(T)=(1-q^{(m-1)/2} T)^m,\quad
					C_{q}=\sum_{j=0}^{m-1}q^j-mq^{(m-1)/2}.
				\end{align}
			Assume that $C_q\ne0$ and $h_q(q^n)\ne f_q(q^n)$ for every integer $n\ge1$, and define 
				\begin{align}
					g_q(T)
					&\coloneqq\frac{h_q(T)-f_q(T)}{C_qT}
					=\prod_{\ell=1}^{m-2}(1-b_{\ell,q}T).
				\end{align}
			Then \cref{thm:qbounded} gives
				\begin{align+}
					&\qHGF{2m-1}
								{2m-2}
								{q,\,q,\,q^{2},\,\dots,\,q^{m},\,q^{2}b_{1,q},\,\dots,\,q^{2}b_{m-2,q}}
								{\underbrace{q^{(m+3)/2},\ldots,q^{(m+3)/2}}_{m},\,qb_{1,q},\,\dots,\,qb_{m-2,q}}
								{q;q}\notag\\
					&\quad=\frac{(1-q^{(m+1)/2})^{m}}{C_{q}qg_{q}(q)}
						\left(1-\frac{\prod_{j=0}^{m-1}(q^{1+j};q)_{\infty}}{(q^{(m+1)/2};q)_{\infty}^{m}}\right),\\
					&\qHGF{2m-1}
								{2m-2}
								{q,\,\underbrace{q^{(m+1)/2},\ldots,q^{(m+1)/2}}_{m},\,q^{2}b_{1,q},\,\dots,\,q^{2}b_{m-2,q}}
								{q^{2},\,q^{3},\,\dots,\,q^{m+1},\,qb_{1,q},\,\dots,\,qb_{m-2,q}}
								{q;q}\notag\\
					&\quad=\frac{(q;q)_{m}}{C_{q}qg_{q}(q)}
						\left(\frac{(q^{(m+1)/2};q)_{\infty}^{m}}{\prod_{j=0}^{m-1}(q^{1+j};q)_{\infty}}-1\right).
				\end{align+}
			Letting $q\to1^-$, we obtain
				\begin{align+}
					&\HGF{2m-1}
								{2m-2}
								{1,\,1,\,2,\,\dots,\,m,\,2-\beta_{1},\,\dots,\,2-\beta_{m-2}}
								{\underbrace{(m+3)/2,\,\dots,\,(m+3)/2}_{m},\,1-\beta_{1},\,\dots,\,1-\beta_{m-2}}
								{1}\notag\\
					&\quad=\frac{((m+1)/2)^{m}}{((m+1)/2)^{m}-m!}
						\left(1-\frac{\Gamma((m+1)/2)^{m}}{\prod_{j=0}^{m-1}j!}\right),\\
					&\HGF{2m-1}
								{2m-2}
								{1,\,\underbrace{(m+1)/2,\,\dots,\,(m+1)/2}_{m},\,2-\beta_{1},\,\dots,\,2-\beta_{m-2}}
								{2,\,3,\,\dots,\,m+1,\,1-\beta_{1},\,\dots,\,1-\beta_{m-2}}
								{1}\notag\\
					&\quad=\frac{m!}{((m+1)/2)^{m}-m!}
						\left(\frac{\prod_{j=0}^{m-1}j!}{\Gamma((m+1)/2)^{m}}-1\right),
				\end{align+}
			where 
				\begin{align}
					\prod_{j=1}^{m-2}(T-\beta_{j})\coloneqq24\frac{(T+(m-1)/2)^{m}-\prod_{j=0}^{m-1}(T+j)}{m(m^{2}-1)}
				\end{align}
		\end{ex}

		\begin{ex} Fix an integer $N\ge 2$ and put $\nu=(N-1)/2N$.
			Set
				\begin{align}
					f_{q}(T)=\prod_{j=0}^{N-1}(1-q^{j/N}T),\quad
					h_{q}(T)=(1-q^{\nu} T)^{N},\quad
					C_{q}=\sum_{j=0}^{N-1}q^{j/N}-Nq^{\nu}.
				\end{align}
			Assume that $C_q\ne0$ and $h_q(q^n)\ne f_q(q^n)$ for every integer $n\ge1$, and define 
				\begin{align}
					g_q(T)
					&\coloneqq\frac{h_q(T)-f_q(T)}{C_qT}
					=\prod_{\ell=1}^{N-2}(1-b_{\ell,q}T).
				\end{align}
			Then \cref{thm:qbounded} gives
				\begin{align+}
					&\qHGF{2N-1}
									{2N-2}
									{q,\,q,\,q^{1+1/N},\,\dots,\,q^{1+(N-1)/N},\,q^{2}b_{1,q},\,\dots,\,q^{2}b_{N-2,q}}
									{\underbrace{q^{2+\nu},\ldots,q^{2+\nu}}_{N},\,qb_{1,q},\,\dots,\,qb_{N-2,q}}
									{q;q}\notag\\
					&\quad=\frac{(1-q^{1+\nu})^{N}}{C_{q}qg_{q}(q)}
						\left(1-\frac{(q;q^{1/N})_\infty}{(q^{(3N-1)/(2N)};q)_\infty^N}\right),\\
					&\qHGF{2N-1}
									{2N-2}
									{q,\,\underbrace{q^{1+\nu},\ldots,q^{1+\nu}}_{N},\,q^{2}b_{1,q},\,\dots,\,q^{2}b_{N-2,q}}
									{q^{2},\,q^{2+1/N},\,\dots,\,q^{2+(N-1)/N},\,qb_{1,q},\,\dots,\,qb_{N-2,q}}
									{q;q}\notag\\
					&\qquad=\frac{(q;q^{1/N})_N}{C_{q}qg_{q}(q)}
						\left(\frac{(q^{(3N-1)/(2N)};q)_\infty^N}{(q;q^{1/N})_\infty}-1\right).
				\end{align+}
			Letting $q\to1^-$, we obtain
				\begin{align+}
					&\HGF{2N-1}
								{2N-2}
								{1,\,1,\,1+1/N,\,\dots,\,1+(N-1)/N,\,2-\beta_{1},\,\dots,\,2-\beta_{N-2}}
								{\underbrace{2+\nu,\dots,2+\nu}_{N},\,1-\beta_{1},\,\dots,\,1-\beta_{N-2}}
								{1}\notag\\
					&\quad=\frac{(N-1)!(3N-1)^{N}}{(N-1)!(3N-1)^{N}-2^{N}(2N-1)!}
						\left(
						1-\frac{\Gamma\!\left(1+\frac{N-1}{2N}\right)^{N}}{(2\pi)^{\frac{N-1}{2}}N^{\frac12-N}(N-1)!}
						\right),\\
					&\HGF{2N-1}
								{2N-2}
								{1,\,\underbrace{1+\nu,\dots,1+\nu}_{N},\,2-\beta_{1},\,\dots,\,2-\beta_{N-2}}
								{2,\,2+1/N,\,\dots,\,2+(N-1)/N,\,1-\beta_{1},\,\dots,\,1-\beta_{N-2}}
								{1}\notag\\
					&\quad=\frac{(2N-1)!}{(N-1)!N^{N}((3N-1)/2N)^{N}-(2N-1)!}
						\left(\frac{(2\pi)^{\frac{N-1}{2}}N^{\frac12-N}(N-1)!}{\Gamma\!\left(1+\frac{N-1}{2N}\right)^{N}}-1\right),
				\end{align+}
			where 
				\begin{align}
					\prod_{j=1}^{N-2}(T-\beta_{j})
					\coloneqq \frac{24N}{N^{2}-1}\left((T+\nu)^{N}-\prod_{j=0}^{N-1}\left(T+\frac{j}{N})\right)\right).
				\end{align}
		\end{ex}

\subsection{Examples of \cref{thm:qmain} not contained in corollaries}
		\begin{ex}
			For $d=0$, $e=1$, set $f_{q}=1$ and $h_q(T)=(1-T/2)(1-T/3)$. 
			Then 
				\begin{align}
					-CTg_{q}(T)=f_{q}(T)-h_{q}(T)=\frac{5}{6}T-\frac{1}{6}T^{2}=\frac{5}{6}T\left(1-\frac{1}{5}T\right),
				\end{align}
			i.e., $C=-5/6$, $g_{q}=1-T/5$. 
			Under the lattice nonvanishing conditions, \cref{thm:qmain} gives
				\begin{align+}
					\qHGF{4}
								{3}
								{q,0,0,q^2/5}
								{q^2/2,q^2/3,q/5}
								{q;q}
					=\frac{(2-q)(3-q)}{q(5-q)}\left(\frac{1}{(q/2,\,q/3;q)_{\infty}}-1\right).
				\end{align+}

			More generally, for $d=0$, $e=1$, set $f_{q}=1$ and $h_q(T)=(1-T/a)(1-T/b)$. 
			Then
				\begin{align}
					-CTg_{q}(T)=f_{q}(T)-h_{q}(T)=\frac{a+b}{ab}T-\frac{1}{ab}T^{2}=\frac{a+b}{ab}T\left(1-\frac{1}{a+b}T\right),
				\end{align}
			i.e., $C=-(a+b)/ab$, $g_{q}=1-T/(a+b)$. 
			Under the lattice nonvanishing conditions
				\begin{align}
					ab(a+b)\neq0,\qquad
					q^{n}\notin{\{a,\,b,\,a+b\}}\qquad(n\ge 1),
				\end{align}
			\cref{thm:qmain} gives
				\begin{align+}
					\qHGF{4}
								{3}
								{q,0,0,q^2/(a+b)}
								{q^2/a,q^2/b,q/(a+b)}
								{q;q}
					=\frac{(a-q)(b-q)}{q(a+b-q)}\left(\frac{1}{(q/a,\,q/b;q)_{\infty}}-1\right).
				\end{align+}
		\end{ex}

		\begin{ex}
			For $d=0$, $e=2$, set $f_{q}=1$ and $h_q(T)=(1-T/2)(1-T/3)(1-T/10)$. 
			Then 
				\begin{align}
					-CTg_{q}(T)=f_{q}(T)-h_{q}(T)=\frac{14}{15}T\left(1-\frac{1}{7}T\right)\left(1-\frac{1}{8}T\right),
				\end{align}
			i.e., $C=-14/15$, $g_{q}=(1-T/7)(1-T/8)$. 
			Under the lattice nonvanishing conditions, \cref{thm:qmain} gives
				\begin{align}
					\qHGF{6}
								{5}
								{q,0,0,0,q^{2}/7,q^{2}/8}
								{q^{2}/2,q^{2}/3,q^{2}/10,q/7,q/8}
								{q;q}
					=\frac{(2-q)(3-q)(10-q)}{q(7-q)(8-q)}\left(\frac{1}{(q/2,\,q/3,\,q/10;q)_{\infty}}-1\right).
				\end{align}

			More generally, for $d=0$, $e=2$, set 
				\begin{align}
					f_{q}=1,\qquad
					h_{q}(T)=\left(1-\frac{T}{a}\right)\left(1-\frac{T}{b}\right)\left(1-\frac{T}{2(a+b)}\right). 
				\end{align}
			Then
				\begin{align}
					-CTg_{q}(T)
					=f_{q}(T)-h_{q}(T)
					=\frac{(a+2b)(2a+b)}{2ab(a+b)}T\left(1-\frac{T}{2a+b}\right)\left(1-\frac{T}{a+2b}\right),
				\end{align}
			i.e., $C=-(a+2b)(2a+b)/2ab(a+b)$, $g_{q}=(1-T/(2a+b))(1-T/(a+2b))$. 
			Under the lattice nonvanishing conditions
				\begin{align}
					ab(a+b)(2a+b)(a+2b)\neq 0,\qquad
					q^{n}\notin{\{a,\,b,\,2a+2b,\,2a+b,\,a+2b\}}\qquad(n\ge 1),
				\end{align}
			\cref{thm:qmain} gives
				\begin{align+}
					&\qHGF{6}
								{5}
								{q,0,0,0,q^{2}/(2a+b),q^{2}/(a+2b)}
								{q^2/a,q^2/b,q^{2}/2(a+b),q/(2a+b),q/(a+2b)}
								{q;q}\notag\\
					&=\frac{(a-q)(b-q)(2a+2b-q)}{q(2a+b-q)(a+2b-q)}\left(\frac{1}{(q/a,\,q/b,\,q/2(a+b);q)_{\infty}}-1\right).
				\end{align+}
		\end{ex}

		\begin{ex}\label{ex:chebyshev}
			Let $m$ be a positive integer, and let $T_m$ denote the \emph{Chebyshev polynomial of the first kind}, 
			characterized by 
				\begin{align}
					T_{m}(\cos\theta)=\cos(m\theta).
				\end{align}
			We have $T_m(1)=1$ and $T_m'(1)=m^2$. Moreover, 
				\begin{align}
					T_m(x)&=2^{m-1}\prod_{\ell=1}^{m}\left(x-\cos\frac{(2\ell-1)\pi}{2m}\right),\\
					T_m(x)-1&=2^{m-1}\prod_{k=0}^{m-1}\left(x-\cos\frac{2\pi k}{m}\right),
				\end{align}
			where the zeros in the second product are counted with multiplicity.
			For $\lambda\ne0$, set $f_{q}(T)=1$ and $h_q(T)=T_m(1-\lambda T)$.
			The relation $h_q(T)=1+CTg_q(T)$, with $g_q(0)=1$, gives
				\begin{align}
					C=h_{q}'(0)=-\lambda m^{2},
					\qquad
					g_{q}(T)=\frac{1-h_{q}(T)}{\lambda m^{2}T}.
				\end{align}
			To simplify the denominator, we choose $\lambda=1/m^{2}$ and set
				\begin{align}
					f_q(T)&=1,\quad 
					h_q(T)=T_m(1-T/m^2),\quad
					C=-1,\quad
					g_q(T)=\frac{1-h_q(T)}{T}.
				\end{align}
			The quotient defining $g_q$ is a polynomial.
			Define
				\begin{align}
					c_\ell&=\frac{1}{m^2\left(1-\cos\frac{(2\ell-1)\pi}{2m}\right)},\quad 1\le\ell\le m,\\
					b_j&=\frac{1}{m^2\left(1-\cos\frac{2\pi j}{m}\right)},\quad 1\le j\le m-1.
				\end{align}
			Since both polynomials have constant term one, the preceding factorizations give
				\begin{align}
					h_q(T)&=\prod_{\ell=1}^{m}(1-c_\ell T),\quad
					g_q(T)=\prod_{j=1}^{m-1}(1-b_jT).
				\end{align}
			Thus $d=0$, $e=m-1$, and $r=K=m$. 
			Under the lattice nonvanishing conditions, \cref{thm:qmain} gives
				\begin{align+}
					&\qHGF{2m}
								{2m-1}
								{q,\,\underbrace{0,\ldots,0}_{m},\,q^{2}b_{1},\,\dots,\,q^{2}b_{m-1}}
								{q^{2}c_{1},\,\dots,\,q^{2}c_{m},\,qb_{1},\,\dots,\,qb_{m-1}}
								{q;q}\notag\\
					&=\frac{T_{m}(1-q/m^{2})}{1-T_{m}(1-q/m^{2})}\left(\frac{1}{(qc_{1},\,\dots,\,qc_{m};q)_{\infty}}-1\right)
				\end{align+}
				In particular, for $m=1$, the products and parameter lists involving $b_{j}$ are empty. 
				\begin{align}
					&\qHGF{2}
								{1}
								{q,\,0}
								{q^{2}}
								{q;q}
					=\frac{1-q}{q}\left(\frac{1}{(q;q)_{\infty}}-1\right).
				\end{align}
		\end{ex}
	All the preceding examples correspond to the case $k=1$. 
	We now give examples for arbitrary positive integers $k$, including the case $k>1$. 
		\begin{ex}
			Let $k\ge1$. 
			For $d=k-1$, $e=0$, and $r=k$, set $f_{q}=(1-T)^{k}-(-T)^{k}$ and $h_q(T)=(1-T)^{k}$. 
			Then 
				\begin{align}
					-CT^{k}g_{q}(T)=f_{q}(T)-h_{q}(T)=-(-1)^{k}T^{k},
				\end{align}
			i.e., $C=(-1)^{k}$, $g_{q}=1$. 
			Since
				\begin{align}
					X^{k}-Y^{k}=\prod_{j=0}^{k-1}(X-\omega_{j}Y),\qquad
					\omega_{j}\coloneqq\exp\left(\frac{2j\pi\sqrt{-1}}{k}\right),
				\end{align}
			it follows that 
				\begin{align}
					f_{q}(T)
					=(1-T)^{k}-(-T)^{k}
					=\prod_{j=0}^{k-1}\left((1-T)+\omega_{j}T\right)
					=\prod_{j=1}^{k-1}\left(1-(1-\omega_{j})T\right).
				\end{align}
			Under the lattice nonvanishing conditions
				\begin{align}
					(1-\omega_{j})q^{n}\neq 1\qquad(1\le j\le k-1,\,n\ge 1)
				\end{align}
			\cref{thm:qmain} gives
				\begin{align+}
					&\qHGF{k+1}
								{k}
								{q,0,q(1-\omega_{1}),\dots,q(1-\omega_{k-1})}
								{q^{2},\dots,q^{2}}
								{q;q^{k}}\notag\\
					&\quad=\frac{(-1)^{k}(1-q)^{k}}{q^{k}}\left(
						1-\frac{(q(1-\omega_{1}),\dots,q(1-\omega_{k-1});q)_{\infty}}{(q;q)_{\infty}^{k}}
						\right),\\
					&\qHGF{k+1}
								{k}
								{q,q,\dots,q}
								{0,q^{2}(1-\omega_{1}),\dots,q^{2}(1-\omega_{k-1})}
								{q;q^{k}}\notag\\
					&\quad=\left(\frac{(-1)^{k}(1-q)^{k}}{q^{k}}-1\right)\left(
						\frac{(q;q)_{\infty}^{k}}{(q(1-\omega_{1}),\dots,q(1-\omega_{k-1});q)_{\infty}}-1
						\right).
				\end{align+}
		\end{ex}

		\begin{ex}
			Let $k\ge1$ and let $\rho$ be a nonzero complex number satisfying
				\begin{align}
					\rho^{k}\neq-\left(\frac{1-q^{n}}{q^{n}(1+q^{n})}\right)^{k}\qquad (n\geq 1).
				\end{align}

			For $d=e=k$ and $r=2k$, set 
				\begin{align}
					f_{q}=(1-T)^{k},\qquad
					h_{q}(T)=(1-T)^{k}+\rho^{k}T^{k}(1+T)^{k},\qquad
					g_{q}(T)=(1+T)^{k}
				\end{align}
			Then 
				\begin{align}
					-CT^{k}g_{q}(T)=f_{q}(T)-h_{q}(T)=-\rho^{k}T^{k}(1+T)^{k},
				\end{align}
			i.e., $C=\rho^{k}$. 
			Since
				\begin{align}
					X^{k}+Y^{k}=\prod_{j=0}^{k-1}(X-\zeta_{j}Y),\qquad
					\zeta_{j}\coloneqq\exp\left(\frac{(2j+1)\pi\sqrt{-1}}{k}\right),\label{eq:factor}
				\end{align}
			it follows that 
				\begin{align}
					h_{q}(T)
					&=(1-T)^{k}+\rho^{k}T^{k}(1+T)^{k}
					=\prod_{j=0}^{k-1}\left((1-T)-\rho\zeta_{j}T(1+T)\right)\\
					&=\prod_{j=0}^{k-1}\left(1-(1+\rho\zeta_{j})T-\rho\zeta_{j}T^{2}\right)
					=\prod_{j=0}^{k-1}(1-c_{j}^{+}T)(1-c_{j}^{-}T),
				\end{align}
			where
				\begin{align}
					c_{j}^{\pm}\coloneqq\frac{1+\rho\zeta_{j}\pm\sqrt{1+6\rho\zeta_{j}+\rho^{2}\zeta_{j}^{2}}}{2}
				\end{align}
			Under the lattice nonvanishing conditions, \cref{thm:qmain} gives
				\begin{align+}
					&\qHGF{3k+1}
								{3k}
								{\underbrace{q,\ldots,q}_{k+1},\underbrace{0,\ldots,0}_{k},\underbrace{-q^{2},\ldots,-q^{2}}_{k}}
								{q^{2}c_{0}^{+},q^{2}c_{0}^{-},\dots,q^{2}c_{k-1}^{+},q^{2}c_{k-1}^{-},\underbrace{-q,\ldots,-q}_{k}}
								{q;q^{k}}\notag\\
					&\quad=\left(1+\frac{(1-q)^{k}}{\rho^{k}q^{k}(1+q)^{k}}\right)\left(
						1-\frac{(q;q)_{\infty}^{k}}{(qc_{0}^{+},qc_{0}^{-},\dots,qc_{k-1}^{+},qc_{k-1}^{-};q)_{\infty}}
						\right),\\
					&\qHGF{3k+1}
								{3k}
								{q,qc_{0}^{+},qc_{0}^{-},\dots,qc_{k-1}^{+},qc_{k-1}^{-},\underbrace{-q^{2},\ldots,-q^{2}}_{k}}
								{\underbrace{q^{2},\ldots,q^{2}}_{k},\underbrace{0,\ldots,0}_{k},\underbrace{-q,\ldots,-q}_{k}}
								{q;q^{k}}\notag\\
					&\quad=\frac{(1-q)^{k}}{\rho^{k}q^{k}(1+q)^{k}}\left(
						\frac{(qc_{0}^{+},qc_{0}^{-},\dots,qc_{k-1}^{+},qc_{k-1}^{-};q)_{\infty}}{(q;q)_{\infty}^{k}}-1
						\right).
				\end{align+}
		\end{ex}

	We next provide a general construction of evaluation formulas based on shared polynomial factors.
		\begin{prop}\label{prop:partset}
			Let $d\ge2$ and $0\le\ell\le d-2$ be integers. 
			Put $s=d-\ell$. 
			Let $a_{1},\dots,a_{d}$ be nonzero complex numbers, and set 
				\begin{align}
					A_{q}&=\prod_{i=\ell+1}^{d}a_{i},\quad
					R_{q}(T)=\prod_{i=1}^{\ell}(1-a_{i}T).
				\end{align}
			Define
				\begin{align}
					f_q(T)=R_{q}(T)\prod_{i=\ell+1}^{d}(1-a_{i}T),\quad
					h_q(T)=R_{q}(T)(1-T)^{s-1}(1-A_{q}T).
				\end{align}
			Then
				\begin{align}
					h_q(T)-f_q(T)
					&=R_q(T)\sum_{j=1}^{s-1}(-1)^j
						\left(\binom{s-1}{j}+A_q\binom{s-1}{j-1}-e_{j}(a_{\ell+1},\dots,a_{d})\right)T^j.
				\end{align}
			Suppose that $D_q(T)\coloneqq h_q(T)-f_q(T)$ is nonzero, and put
				\begin{align}
					k=\operatorname{ord}_{T=0}D_q(T),\quad
					C_q=[T^k]D_q(T),\quad
					g_q(T)=\frac{D_q(T)}{C_qT^k}.
				\end{align}
			Then $1\le k\le s-1$, $g_q(0)=1$, $\deg g_q\le d-1-k\le d-2$. 
			Whenever $f_q(q^n)g_q(q^n)h_q(q^n)\ne0$ $(n\ge1)$, \cref{thm:qmain} applies with $K=d$ and argument $q^k$.

			Its infinite-product factor reduces to
				\begin{align+}
					\prod_{n=1}^{\infty}\frac{f_q(q^n)}{h_q(q^n)}
					&=\frac{\prod_{i=\ell+1}^{d}(qa_i;q)_\infty}{(q;q)_\infty^{s-1}(qA_q;q)_\infty}.
				\end{align+}
			In particular, if $\sum_{i=\ell+1}^{d}a_i\ne(s-1)+A_q$, then $k=1$,
				\begin{align}
					C_q=\sum_{i=\ell+1}^{d}a_i-(s-1)-A_q,
				\end{align}
			and \cref{thm:qbounded} applies under the same nonvanishing hypotheses.
		\end{prop}
		\begin{proof}
			Expand the two products $(1-T)^{s-1}(1-A_qT)$ and $\prod_{i=\ell+1}^{d}(1-a_iT)$.
			Their constant terms are both one, and their leading coefficients are both $(-1)^sA_q$.
			Subtracting gives the displayed expression for $D_q$. 

			Since $R_q(0)=1$, the order of vanishing of $D_q$ at zero is between one and $s-1$. 
			Moreover, $\deg D_q\le d-1$, so $g_q(0)=1$ and $\deg g_q\le d-1-k$. 
			Both $f_q$ and $h_q$ have degree $d$. 
			Thus \cref{thm:qmain} applies under the stated nonvanishing hypotheses. 
			The shared factors corresponding to $a_1,\ldots,a_\ell$ cancel in the infinite-product quotient.
			Finally, the coefficient of $T$ in $D_q$ is $\sum_{i=\ell+1}^{d}a_i-(s-1)-A_q$.
		\end{proof}

		\begin{ex}
			Let $\ell\geq 0$ be an integer, and let $a_{1},\dots,a_{\ell}$ be nonzero complex numbers such that
				\begin{align}
					a_{i}q^{n}\neq 1\qquad (1\leq i\leq\ell,\ n\geq 1).
				\end{align}
			For $k=2$, $d=r=\ell+3$, and $e=\ell$, set
				\begin{align}
					&f_{q}=R_{q}(T)(1+2T)^{3},\qquad
					h_q(T)=R_{q}(T)(1-T)^{2}(1+8T),\\
					&-CT^{2}g_{q}(T)=f_{q}(T)-h_{q}(T)=27T^{2}R_{q}(T),
				\end{align}
			i.e., $C=-27$, $g_{q}=R_{q}(T)$. 
			Under the lattice nonvanishing conditions
				\begin{align}
					q^{n}\notin{\left\{-\frac{1}{2},\,-\frac{1}{8}\right\}}\qquad(n\ge 1)
				\end{align}
			\cref{prop:partset} gives
				\begin{align+}
					\qHGF{4}
								{3}
								{q,-2q,-2q,-2q}
								{q^{2},q^{2},-8q^{2}}
								{q;q^{2}}
					&=\frac{(1-q)^{2}(1+8q)}{27q^{2}}\left(
						\frac{(-2q,-2q,-2q;q)_{\infty}}{(q,q,-8q;q)_{\infty}}-1
						\right),\\
					\qHGF{4}
								{3}
								{q,q,q,-8q}
								{-2q^{2},-2q^{2},-2q^{2}}
								{q;q^{2}}
					&=\frac{(1+2q)^{3}}{27q^{2}}\left(1-\frac{(q,q,-8q;q)_{\infty}}{(-2q,-2q,-2q;q)_{\infty}}\right).
				\end{align+}
		\end{ex}

		\begin{ex}
			Let $k\geq 1$ and $\ell\geq 0$ be integers, and let $a_{1},\dots,a_{\ell}$ be nonzero complex numbers such that
				\begin{align}
					a_{i}q^{n}\neq 1\qquad (1\leq i\leq\ell,\ n\geq 1).
				\end{align}
			Let $\rho$ be a nonzero complex number satisfying
				\begin{align}
					\rho^{k}\neq-\left(\frac{(1-q^{n})^{2}}{q^{n}}\right)^{k}\qquad (n\geq 1).
				\end{align}
			For $d=\ell+2k$ and $s=2k$, set
				\begin{align}
					&f_{q}=R_{q}(T)((1-T)^{2k}+\rho^{k} T^{k}),\qquad
					h_q(T)=R_{q}(T)(1-T)^{2k},
				\end{align}
			Then
				\begin{align}
					&-CT^{k}g_{q}(T)=f_{q}(T)-h_{q}(T)=\rho^{k} T^{k}R_{q}(T),
				\end{align}
			i.e., $C=-\rho^{k}$, $g_{q}=R_{q}(T)$. 
			By the assumptions on $a_{1},\dots,a_{\ell}$ and $\rho$, the lattice nonvanishing conditions are satisfied. 
			By factorization \cref{eq:factor}, it follows that 
				\begin{align}
					(1-T)^{2k}+\rho^{k} T^{k}
					=\prod_{j=0}^{k-1}\left((1-T)^{2}-\rho\zeta_{j}T\right)
					=\prod_{j=0}^{k-1}(T^{2}-(2+\rho\zeta_{j})T+1)
					=\prod_{j=0}^{k-1}(1-\alpha_{j}^{+}T)(1-\alpha_{j}^{-}T),
				\end{align}
			where
				\begin{align}
					\alpha_{j}^{\pm}\coloneqq\frac{2+\rho\zeta_{j}\pm\sqrt{\rho\zeta_{j}(4+\rho\zeta_{j})}}{2},\\
				\end{align}
			Since $\alpha_{j}^{+}\alpha_{j}^{-}=1$, we have
				\begin{align}
					A_{q}
					=\prod_{j=0}^{k-1}\alpha_{j}^{+}\alpha_{j}^{-}
					=1.
				\end{align}
			Applying Theorem~1.1 via \cref{prop:partset} and cancelling the common upper and lower parameters, we obtain
				\begin{align+}
					&\qHGF{2k+1}
								{2k}
								{q,q\alpha_{0}^{+},q\alpha_{0}^{-},\dots,q\alpha_{k-1}^{+},q\alpha_{k-1}^{-}}
								{q^{2},\dots,q^{2}}
								{q;q^{k}}\notag\\
					&\quad=\frac{(1-q)^{2k}}{\rho^{k} q^{k}}\left(
						\frac{(q\alpha_{0}^{+},q\alpha_{0}^{-},\dots,q\alpha_{k-1}^{+},q\alpha_{k-1}^{-};q)_{\infty}}
							{(q;q)_{\infty}^{2k}}-1
						\right),\\
					&\qHGF{2k+1}
								{2k}
								{q,q,\dots,q}
								{q^{2}\alpha_{0}^{+},q^{2}\alpha_{0}^{-},\dots,q^{2}\alpha_{k-1}^{+},q^{2}\alpha_{k-1}^{-}}
								{q;q^{k}}\notag\\
					&\quad=\left(1+\frac{(1-q)^{2k}}{\rho^{k} q^{k}}\right)
						\left(
						1-\frac{(q;q)_{\infty}^{2k}}
							{(q\alpha_{0}^{+},q\alpha_{0}^{-},\dots,q\alpha_{k-1}^{+},q\alpha_{k-1}^{-};q)_{\infty}}
						\right).
				\end{align+}
			Note that no further cancellation between the upper and lower parameters occurs in either evaluation, 
			since $\alpha_{j}^{+}\alpha_{j}^{-}=1$ and the lattice nonvanishing conditions imply
				\begin{align}
					\alpha_{j}^{\pm}\notin\{q,q^{-1}\}\qquad(0\leq j\leq k-1).
				\end{align}
		\end{ex}

\section*{Acknowledgments}
	The author would like to thank Professor Genki Shibukawa for valuable discussions and helpful comments. 
	The author also wishes to express his sincere gratitude to his doctoral advisor, Professor Yasuo Ohno, 
	for his guidance, constant encouragement, and interest in this work, which formed the basis of the author's 
	doctoral dissertation. 

\nocite*{}
\providecommand{\bibname}{References}
\renewcommand{\bibname}{References}
\renewcommand{\refname}{\bibname}
\bibliographystyle{amsalpha}
\bibliography{my_conj666}
\end{document}